\documentclass[11pt]{amsart}

\usepackage[T1]{fontenc}
\usepackage{lmodern}
\usepackage{microtype}
\usepackage[margin=1.15in]{geometry}
\usepackage{amsmath,amssymb,amsthm}
\usepackage{graphicx}
\usepackage{booktabs}
\usepackage{tikz}
\usetikzlibrary{arrows.meta,decorations.pathmorphing,calc}
\usepackage[colorlinks=true,linkcolor=blue!50!black,citecolor=blue!50!black,urlcolor=blue!50!black]{hyperref}

\graphicspath{{figures/}}

\newtheorem{theorem}{Theorem}[section]

\theoremstyle{definition}
\newtheorem{definition}[theorem]{Definition}
\newtheorem{example}[theorem]{Example}
\theoremstyle{remark}
\newtheorem{remark}[theorem]{Remark}

\newcommand{\Z}{\mathbb{Z}}
\newcommand{\Q}{\mathbb{Q}}
\newcommand{\R}{\mathbb{R}}

\newcommand{\OK}{\mathcal{O}_K}
\newcommand{\pp}{\mathfrak{p}}
\newcommand{\qq}{\mathfrak{q}}
\newcommand{\sm}{\sqrt{-5}}

\tikzset{wavy/.style={-{Stealth[length=2.2mm]}, thick, decorate,
  decoration={snake, amplitude=0.45mm, segment length=2.6mm, post length=2mm}}}

\begin{document}

\title{Ideal elements in mathematics and Persian Sufi poetry}
\author{Kiumars Kaveh}
\address{Department of Mathematics, University of Pittsburgh}
\email{kaveh@pitt.edu}
\author{Vijay M. Patankar}
\address{Pune, Maharashtra, India}
\email{vijaypatankar@gmail.com}
\thanks{Based on a talk given at the Pitt Math Undergraduate Seminar,  University of Pittsburgh, March 22, 2022.}
\date{}

\begin{abstract}
Kummer introduced \emph{ideal numbers} to restore unique factorization in
rings of cyclotomic integers, and Dedekind later made them precise as
\emph{ideals}: sets of ordinary numbers standing in for a missing one.
Dedekind used the same idea to construct the \emph{real numbers} from the
rationals via cuts. We explore the similarity between these two
constructions and the story of Simorgh, the mystical bird in the Sufi
poetry book \emph{Conference of the Birds} (12th century). 
This note is aimed at undergraduate students in mathematics.
\end{abstract}

\maketitle

\section{Introduction: the conference of the birds}

\begin{figure}[ht]
  \centering
  \includegraphics[width=0.85\textwidth]{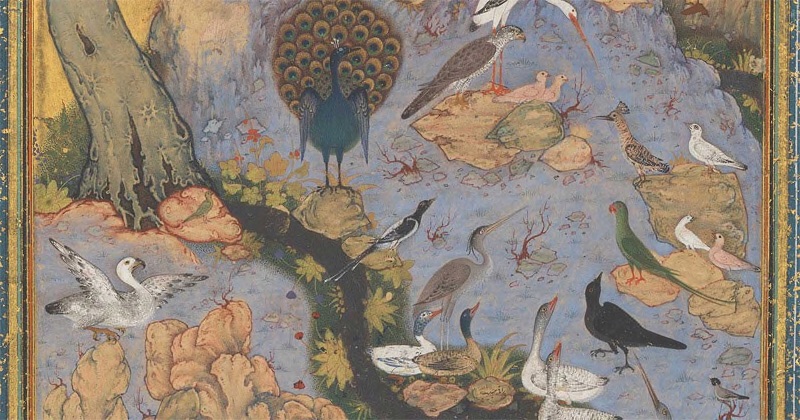}
  \caption{Detail of \emph{The Conference of the Birds}, painting by
    Habiballah of Sava (ca.~1600), folio~11r of a manuscript of Attar's
    \emph{Mantiq al-Tayr}. The Metropolitan Museum of Art, New York
    (63.210.11).}
  \label{fig:birds}
\end{figure}

In \emph{Mantiq al-Tayr}, known in
English as \emph{The Conference of the Birds}, the twelfth-century Persian
Sufi poet Farid al-Din Attar of Nishapur tells how all the birds of the world
gather to embark on an epic search for the legendary mystical \emph{Simorgh}, the
king of the birds, who lives on top of Mount Qaf (Ghaaf)
\cite{Attar}; see Figure~\ref{fig:birds}. Led by the hoopoe, the birds cross
seven valleys. Most of them turn back or die on the way and in the end
only thirty birds reach the summit. There they realize that the Simorgh is
nothing but themselves: in Persian \emph{si} means ``thirty'' and
\emph{morgh} means ``bird'', so the thirty birds, \emph{si morgh}, are the
Simorgh. 

The mathematical story in this note follows the same idea. In both of the
examples one is \emph{in search of} an element that does not exist in the given
number system, an ``ideal'' element, and the resolution is that the
sought-for element can be identified with the very collection of ordinary elements
that are \emph{pointing} to it. The ideal element \emph{is} the collection.

In Section~\ref{sec:FLT} we recall how Fermat's Last Theorem led to the ring
$\Z[\zeta_p]$ and to the question of unique factorization there. In
Sections~\ref{sec:Kummer} and~\ref{sec:DK} we describe Kummer's ideal numbers
and the general theories of Dedekind and Kronecker, and in
Section~\ref{sec:ideals} we explain Dedekind's notion of an ideal in a ring.
In Section~\ref{sec:reals} we see precisely the same idea at work in the construction
of the real numbers. In Section~\ref{sec:conclusion} we observe the similarity of the two
constructions. Finally, in Section~\ref{sec:more} we describe further
ideal elements: points at infinity and points viewed as ideals.

\section{Fermat's Last Theorem and cyclotomic integers}\label{sec:FLT}

\begin{theorem}[Fermat's Last Theorem]\label{thm:FLT}
  For $n \geq 3$ the equation
  \[
    x^n + y^n = z^n
  \]
  has no integer solutions $x, y, z$ with $x, y, z \neq 0$.
\end{theorem}

\begin{figure}[t]
  \centering
  \includegraphics[width=0.42\textwidth]{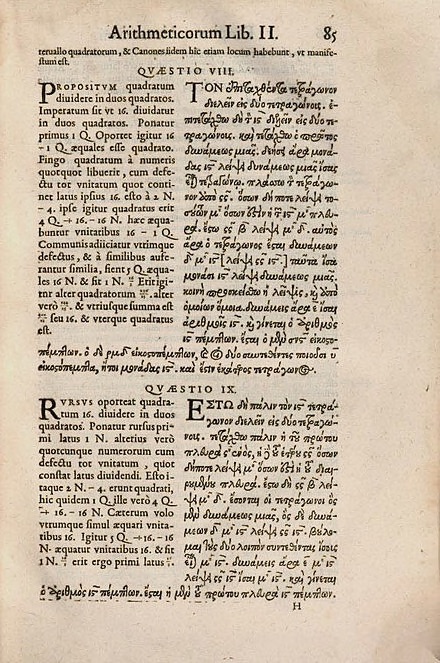}
  \caption{Problem~II.8 in Bachet's 1621 edition of Diophantus'
    \emph{Arithmetica}. Fermat's famous note was written in the margin of
    his copy of this edition.}
  \label{fig:diophantus}
\end{figure}

Around 1637 Fermat wrote in the margin of his copy of Bachet's edition of
Diophantus' \emph{Arithmetica}, next to Problem~II.8 (to divide a given
square into two squares; see Figure~\ref{fig:diophantus}), that he had a
truly marvelous proof of this statement which the margin was too narrow to
contain. The theorem was finally proved by Wiles, with Taylor, in 1995
\cite{Wiles, TaylorWiles}. Before this successful proof, during the nineteenth century, various attempts to prove it gave birth to the theory of algebraic numbers \cite{Edwards}.

It is enough to prove Theorem~\ref{thm:FLT} for $n = 4$ and for $n = p$ an
odd prime. Indeed, every $n \geq 3$ is divisible by $4$ or by an odd prime,
and if $n = mk$ then a solution $(x, y, z)$ for the exponent $n$ gives the
solution $(x^m, y^m, z^m)$ for the exponent $k$. The case $n = 4$ was
settled by Fermat himself, using his method of infinite descent.

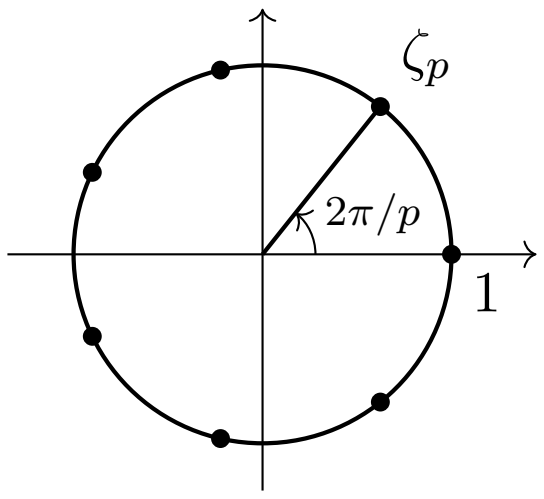
\begin{figure}[t]
  \centering
  \begin{tikzpicture}[scale=1.25]
    \draw[->] (-1.35,0) -- (1.45,0);
    \draw[->] (0,-1.25) -- (0,1.3);
    \draw[thick] (0,0) circle (1);
    \foreach \k in {0,...,6} {
      \fill (360/7*\k:1) circle (0.05);
    }
    \draw[thick] (0,0) -- (360/7:1);
    \draw[->] (0.28,0) arc (0:360/7:0.28);
    \node at (20:0.62) {\scriptsize $2\pi/p$};
    \node[above right] at (360/7:1) {$\zeta_p$};
    \node[below right] at (1,0) {$1$};
  \end{tikzpicture}
  \caption{The point $\zeta_p = e^{2\pi i/p}$ on the unit circle, together
    with the other $p$-th roots of unity $\zeta_p^k$ (drawn for $p = 7$).}
  \label{fig:roots}
\end{figure}

In 1847 Gabriel Lam\'e proposed the following approach for an odd prime $p$.
Let
\[
  \zeta_p = e^{2\pi i/p}
\]
be a primitive $p$-th root of unity (Figure~\ref{fig:roots}). Since
$t^p - 1 = \prod_{k=0}^{p-1} (t - \zeta_p^k)$ and $p$ is odd, setting
$t = -x/y$ and clearing the denominators gives the factorization
\begin{equation}\label{eq:factor}
  x^p + y^p = (x + y)(x + \zeta_p y)\cdots(x + \zeta_p^{p-1} y) = z^p .
\end{equation}

The factors on the right-hand side of~\eqref{eq:factor} live in the ring
\[
  \Z[\zeta_p] = \{\, a_0 + a_1 \zeta_p + \cdots + a_{p-1} \zeta_p^{p-1}
  \mid a_i \in \Z \,\},
\]
which sits inside the field
\[
  \Q(\zeta_p) = \{\, a_0 + a_1 \zeta_p + \cdots + a_{p-1} \zeta_p^{p-1}
  \mid a_i \in \Q \,\}.
\]
(These expressions are not unique, since
$1 + \zeta_p + \cdots + \zeta_p^{p-1} = 0$; in fact
$1, \zeta_p, \ldots, \zeta_p^{p-2}$ is a basis of $\Q(\zeta_p)$ over $\Q$.)
The field $\Q(\zeta_p)$ is the \emph{$p$-th cyclotomic field}. It is a basic
example of a \emph{number field}, that is, a finite extension of $\Q$, and
$\Z[\zeta_p]$ is its \emph{ring of integers}, the basic example of a ring of
integers of a number field \cite{Washington}.

Recall that an integral domain is a \emph{unique factorization domain} (UFD)
if every nonzero nonunit is a product of irreducible elements, uniquely up to
order and multiplication by units. For example, the ring of Gaussian
integers $\Z[i] = \Z [ \sqrt{-1} ] = \Z[\zeta_4]$ is a UFD. If $\Z[\zeta_p]$ were also a UFD,
one could argue as one argues in the case of ordinary integers: when the factors
in~\eqref{eq:factor} are pairwise coprime and their product is a $p$-th
power, each factor $x + \zeta_p^k y$ must be a unit times a $p$-th power in
$\Z[\zeta_p]$. Lam\'e announced to the Paris Academy on 1~March 1847 a proof of Fermat's Last Theorem along these
lines, but it rested on the assumption that $\Z[\zeta_p]$ is a UFD. As
Liouville immediately pointed out, there was no reason to believe this, and
in fact it is false in general. 

\begin{example}\label{ex:23}
  The ring $\Z[\zeta_{23}]$ is not a UFD; its class number (see
  Remark~\ref{rem:classnumber}) is $3$. In fact, for a prime $p$ the ring
  $\Z[\zeta_p]$ is a UFD if and only if $p \leq 19$
  \cite{MasleyMontgomery, Washington}.
\end{example}

\section{Kummer's ideal numbers}\label{sec:Kummer}

\begin{figure}[ht]
  \centering
  \includegraphics[width=0.24\textwidth]{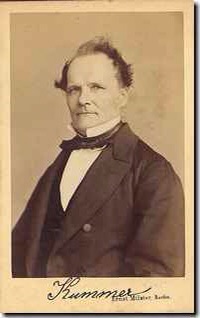}
  \caption{Ernst Eduard Kummer (1810--1893).}
  \label{fig:kummer}
\end{figure}

Ernst Kummer (Figure~\ref{fig:kummer}) had already noticed in the 1840s that
$\Z[\zeta_p]$ is not always a UFD \cite{Edwards}. His remarkable discovery
was that unique factorization can be restored by enlarging the class of numbers by introducing new
\emph{``ideal'' numbers} \cite{Kummer}: ideal prime factors which do not
exist in $\Z[\zeta_p]$ itself, but which behave as if they \emph{divide} its
elements. With these ideal numbers adjoined, every nonzero element of $\Z[\zeta_p]$
factors uniquely into ideal primes.

\begin{figure}[ht]
  \centering
  \begin{tikzpicture}[x=5mm,y=5mm,line width=0.9pt]
    \begin{scope}[shift={(0,-1)}]
      \draw (0,0) rectangle (3,2);
      \draw[blue!70!cyan] (0,1) -- (3,1) (1,0) -- (1,2) (2,0) -- (2,2);
    \end{scope}
    \begin{scope}[shift={(8,2)}]
      \draw (0,0) -- (2,0) -- (2,1) -- (1,1) -- (1,2) -- (0,2) -- cycle;
      \draw[blue!70!cyan] (0,1) -- (1,1) (1,0) -- (1,1);
      \begin{scope}[shift={(0.5,0.5)}]
        \draw (1,1) -- (1,2) -- (3,2) -- (3,0) -- (2,0) -- (2,1) -- cycle;
        \draw[blue!70!cyan] (2,1) -- (2,2) (2,1) -- (3,1);
      \end{scope}
    \end{scope}
    \begin{scope}[shift={(8,-4.5)}]
      \draw (0,0) rectangle (3,1);
      \draw[blue!70!cyan] (1,0) -- (1,1) (2,0) -- (2,1);
      \draw (0,1.6) rectangle (3,2.6);
      \draw[blue!70!cyan] (1,1.6) -- (1,2.6) (2,1.6) -- (2,2.6);
    \end{scope}
    \begin{scope}[shift={(17,-1.2)}]
      \foreach \i in {0,1,2} \foreach \j in {0,1}
        \draw (1.5*\i,1.5*\j) rectangle ++(1,1);
    \end{scope}
    \draw[wavy] (4,0.8)  -- (7.3,2.6);
    \draw[wavy] (4,-0.8) -- (7.3,-3.0);
    \draw[wavy] (12.3,2.8)  -- (16.3,0.9);
    \draw[wavy] (11.8,-3.0) -- (16.3,-0.9);
    \node at (9.75,-5.5) {\small not unique};
    \node at (19,-2.4) {\small unique};
  \end{tikzpicture}
  \caption{A visualization of unique factorization. The same shape can be
    cut into ``irreducible'' pieces in two different ways (middle), but both
    are coarsenings of one finer subdivision (right), whose pieces play the
    role of ideal prime factors.}
  \label{fig:tiles}
\end{figure}
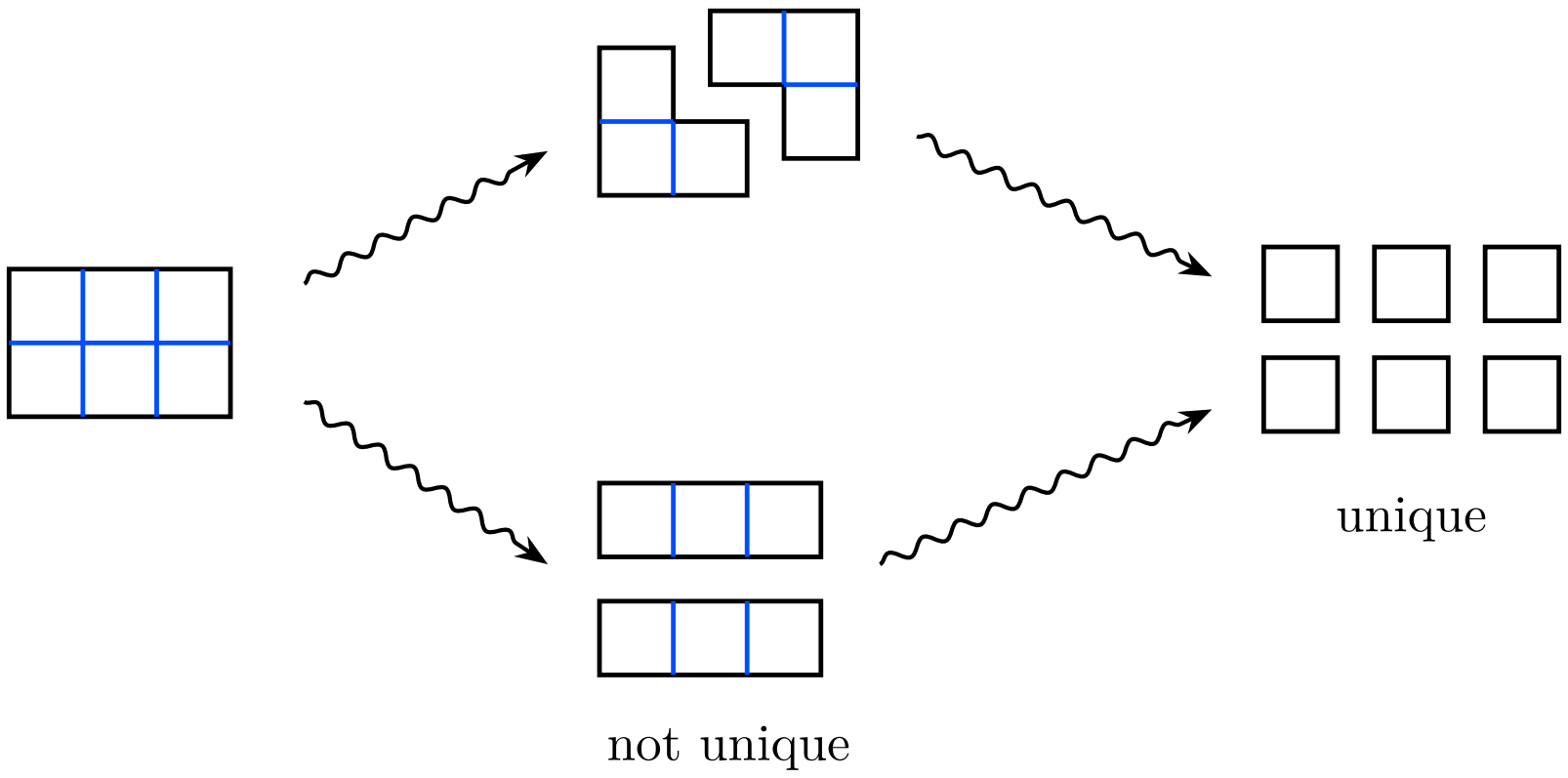

Figure~\ref{fig:tiles} offers a visualization. Think of an element as a
shape and of a factorization as a way of cutting the shape into pieces that
cannot be cut any further within the ring. The same shape may be cut into
irreducible pieces in two different ways. Both ways, however, are
coarsenings of a single finer subdivision, and the pieces of this finer
subdivision are the ideal prime factors. They are not themselves elements of
the ring, but in terms of them the factorization is unique. A concrete
instance of this picture is worked out in Example~\ref{ex:sqrt-5} below.

Kummer used his ideal numbers to prove Fermat's Last Theorem for the
so-called \emph{regular primes}. A prime $p$ is regular if $p$ does not
divide the class number $h_p$ of $\Q(\zeta_p)$, the integer that measures how
far $\Z[\zeta_p]$ is from being a UFD (Remark~\ref{rem:classnumber}). Kummer
also found a practical test: $p$ is regular if and only if $p$ divides none
of the numerators of the Bernoulli numbers $B_2, B_4, \ldots, B_{p-3}$
\cite{Washington}. All primes below $37$ are regular, while $37$, $59$ and
$67$ are the first irregular ones. It is known that there are infinitely
many irregular primes, but it is still unknown whether there are infinitely
many regular primes.

\section{Dedekind and Kronecker}\label{sec:DK}

\begin{figure}[ht]
  \centering
  \begin{minipage}[b]{0.45\textwidth}
    \centering
    \includegraphics[height=4.6cm]{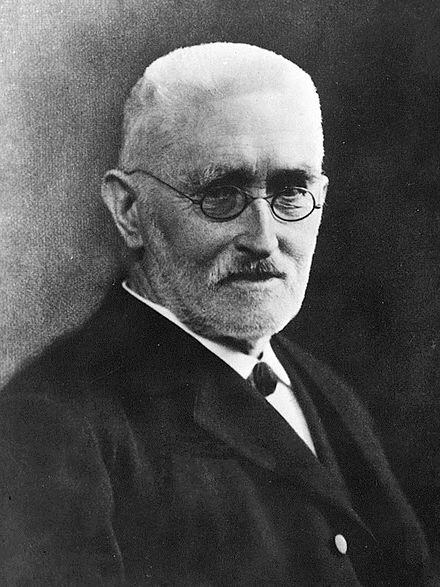}\\[2pt]
    {\small Richard Dedekind (1831--1916)}
  \end{minipage}\hfill
  \begin{minipage}[b]{0.45\textwidth}
    \centering
    \includegraphics[height=4.6cm]{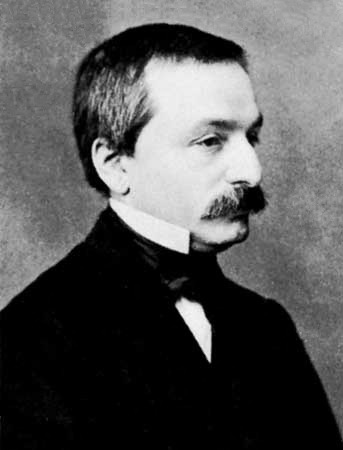}\\[2pt]
    {\small Leopold Kronecker (1823--1891)}
  \end{minipage}
  \caption{Dedekind and Kronecker.}
  \label{fig:DK}
\end{figure}

Richard Dedekind and Leopold Kronecker (Figure~\ref{fig:DK}) both gave
general constructions of Kummer's ideal numbers, valid in the ring of
integers of an arbitrary number field. Dedekind's construction led to
\emph{ideal theory}, built on the notion of an ideal in a ring, which he
named in honor of Kummer's ideal numbers \cite{DedekindIdeals}. Kronecker's
construction led to \emph{divisor theory} \cite{Kronecker}.

The two men had very different philosophies. Kronecker believed that
everything in mathematics should be \emph{constructive}, ultimately
reducible to finite manipulations with the integers; Heinrich Weber recalls
him saying that God made the integers and all else is the work of man.
Accordingly, Kronecker was skeptical of Dedekind's ideal theory, which takes
infinite sets as its basic objects, and he dismissed Cantor's theory of
cardinal numbers altogether. Dedekind's point of view prevailed: ideals
are nowadays a standard topic in commutative algebra, and we turn to them
now.

\section{Ideals in a ring}\label{sec:ideals}

Throughout, $R$ is a commutative ring with $1$. Fix $x \in R$ and consider
the set
\[
  I = xR = \{\, x r \mid r \in R \,\}
\]
of all multiples of $x$. Thus, $a \in I$ means $a = x r $ for some $r \in R$,
that is, $a$ is divisible by $x$. Dedekind's question was:
\begin{quote}
  \emph{How can one characterize the subsets of $R$ of the form ``all
  multiples of some element'' without referring to the element?}
\end{quote}
The set $xR$ is nonempty, it is closed under addition, and it is closed
under multiplication by arbitrary elements of $R$. This motivates the
following definition.

\begin{definition}\label{def:ideal}
  A subset $I \subseteq R$ is an \emph{ideal} if $I \neq \emptyset$ and
  \begin{enumerate}
    \item[(1)] if $a, b \in I$, then $a + b \in I$;
    \item[(2)] if $a \in I$ and $b \in R$, then $ab \in I$.
  \end{enumerate}
\end{definition}

(Taking $b = 0$ and $b = -1$ in (2) shows that $0 \in I$ and that $I$ is
closed under negation, so an ideal is an additive subgroup of $R$.) An ideal
of the form $xR$ is called \emph{principal} and is denoted $(x)$; more
generally, $(x_1, \ldots, x_k) = x_1R + \cdots + x_kR$ denotes the ideal
generated by $x_1, \ldots, x_k$.

The idea behind the definition is that an ideal $I$ should be thought of as
\[
  I = \text{all elements of $R$ divisible by an ``ideal'' element},
\]
where the ideal element may not exist in $R$ at all:
\[
  \begin{tikzpicture}[baseline=(c.base)]
    \node (c) at (0,0) {$x = {?}$};
    \foreach \a in {0,60,...,300}
      \draw[-{Stealth}] (\a+30:1.0) -- (\a+30:0.55);
  \end{tikzpicture}
\]
Just as in the story of Conference of the Birds, there is no need to find $x$: the set $I$ itself can serve as the ideal element.

\begin{definition}
  The \emph{product} of two ideals $I, J \subseteq R$ is the ideal
  \[
    IJ = \Bigl\{\, \sum_i a_i b_i \;\Bigm|\; a_i \in I,\ b_i \in J \,\Bigr\},
  \]
  where the sums are finite. An ideal $P \subseteq R$ is \emph{prime} if
  $P \neq R$ and for all $a, b \in R$,
  \[
    ab \in P \implies a \in P \text{ or } b \in P.
  \]
\end{definition}

For principal ideals we have $(x)(y) = (xy)$, so multiplication of ideals
extends multiplication of elements; moreover $(x) \supseteq (y)$ if and only
if $x \mid y$. The definition of a prime ideal is modeled on
\emph{Euclid's lemma}: if $p$ is a prime number and $p \mid ab$, then
$p \mid a$ or $p \mid b$. In the language of ideals this says exactly that
$(p)$ is a prime ideal of $\Z$. (Every ideal of $\Z$ is principal, of the
form $(n)$, and the prime ideals of $\Z$ are $(0)$ and $(p)$ for $p$ prime.)

The following theorem is the precise form of Kummer's discovery.

\begin{theorem}[Dedekind]\label{thm:Dedekind}
  Let $K = \Q(\zeta_n)$, or more generally any finite extension of $\Q$, and
  let $R = \Z[\zeta_n]$, or more generally the ring of integers $\OK$ of
  $K$. Then every nonzero ideal of $R$ factors as a product of prime
  ideals, and this factorization is unique up to the order of the factors.
\end{theorem}

\begin{remark}\label{rem:classnumber}
  Elements of $R$, up to units, correspond to principal ideals, and the nonprincipal
  ideals are precisely the ``ideal numbers'' that are missing from $R$. In
  the situation of Theorem~\ref{thm:Dedekind}, $R$ is a UFD if and only if
  every ideal of $R$ is principal. The failure of this is measured by the
  \emph{ideal class group} of $K$, the group of nonzero fractional ideals
  modulo principal ones, which is always finite; its order $h_K$ is the
  \emph{class number} of $K$. Thus $R$ is a UFD exactly when $h_K = 1$.
\end{remark}

\begin{example}\label{ex:sqrt-5}
  The simplest example of non-unique factorization occurs in the ring of
  integers $\Z[\sm]$ of $\Q(\sm)$, where
  \[
    6 = 2 \cdot 3 = (1 + \sm)(1 - \sm).
  \]
  Using the norm $N(a + b\sm) = a^2 + 5b^2$, which is multiplicative, one
  checks that $2$, $3$ and $1 \pm \sm$ (of norms $4$, $9$ and $6$) are
  irreducible, because no element has norm $2$ or $3$; and they are not
  associates of one another, since the only units are $\pm 1$. So these are
  two genuinely different factorizations into irreducibles. Now consider the
  ideals
  \[
    \pp = (2, 1 + \sm), \qquad \qq = (3, 1 + \sm), \qquad
    \qq' = (3, 1 - \sm).
  \]
  These are prime ideals, none of them principal, and a direct computation
  gives
  \[
    (2) = \pp^2, \qquad (3) = \qq\qq', \qquad (1 + \sm) = \pp\qq, \qquad
    (1 - \sm) = \pp\qq'.
  \]
  Hence $(6) = \pp^2 \qq \qq'$, and the two factorizations of $6$ are just
  two ways of grouping the same four ideal prime factors
  (Figure~\ref{fig:tiles2}), exactly as in Figure~\ref{fig:tiles}.
  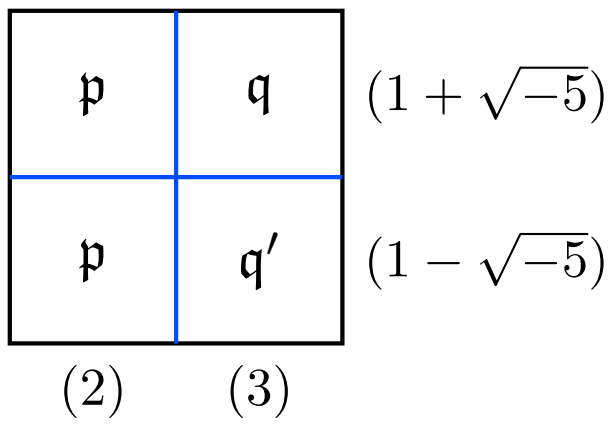
\begin{figure}[ht]
  \begin{center}
    \begin{tikzpicture}[x=11mm,y=11mm,line width=0.8pt]
      \draw (0,0) rectangle (2,2);
      \draw[blue!70!cyan] (1,0) -- (1,2) (0,1) -- (2,1);
      \node at (0.5,1.5) {$\pp$};  \node at (1.5,1.5) {$\qq$};
      \node at (0.5,0.5) {$\pp$};  \node at (1.5,0.5) {$\qq'$};
      \node[below] at (0.5,0) {\small $(2)$};
      \node[below] at (1.5,0) {\small $(3)$};
      \node[right] at (2,1.5) {\small $(1+\sm)$};
      \node[right] at (2,0.5) {\small $(1-\sm)$};
    \end{tikzpicture}
  \end{center}
  \caption{The four prime ideal factors of $(6)$ in $\Z[\sm]$: the columns give
    $(2)(3)$ and the rows give $(1+\sm)(1-\sm)$.}
  \label{fig:tiles2}
  \end{figure}
  The columns give $(2)(3)$, the rows give $(1 + \sm)(1 - \sm)$, and the
  four cells are the unique factorization of $(6)$ into prime ideals. The
  class number of $\Q(\sm)$ is $2$.
\end{example}

\section{The construction of the real numbers}\label{sec:reals}

\begin{figure}[ht]
  \centering
  \begin{tikzpicture}[scale=1.3]
    \draw[->] (-0.2,0) -- (3.2,0);
    \draw[->] (0,-0.2) -- (0,2.4);
    \draw[thick, domain=0.5:2.6, smooth, samples=50]
      plot (\x, {0.4 + 0.25*\x*\x});
    \draw[dashed] (0,1.2) -- (2.9,1.2);
    \node[left] at (0,1.2) {$c$};
    \draw[dotted] (0.5,0) -- (0.5,{0.4+0.25*0.25});
    \draw[dotted] (2.6,0) -- (2.6,{0.4+0.25*2.6*2.6});
    \draw[dotted] (1.789,0) -- (1.789,1.2);
    \fill (1.789,1.2) circle (0.035);
    \node[below] at (0.5,0) {$a$};
    \node[below] at (1.789,0) {$x$};
    \node[below] at (2.6,0) {$b$};
    \node[right] at (2.6,{0.4+0.25*2.6*2.6}) {$f$};
  \end{tikzpicture}
  \caption{The intermediate value theorem: there is $x \in [a, b]$ with
    $f(x) = c$.}
  \label{fig:IVT}
\end{figure}
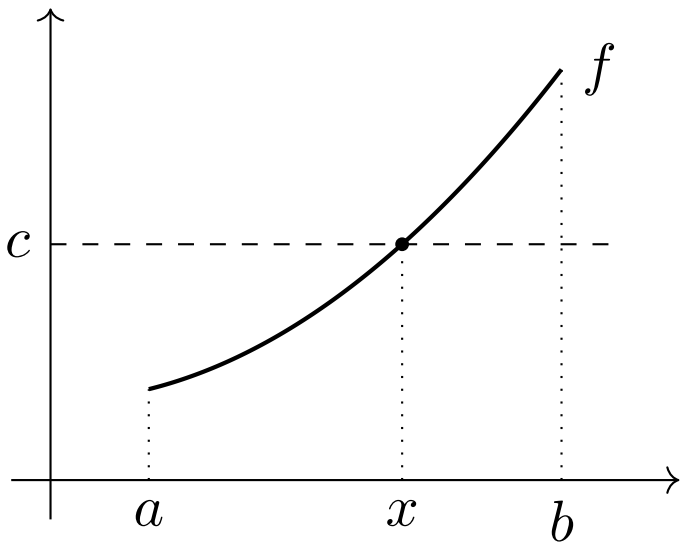

Kronecker's objection to infinite sets also applies to much of analysis. A
standard example of a non-constructive theorem is the intermediate value
theorem: if $f \colon [a, b] \to \R$ is continuous and $c$ lies between
$f(a)$ and $f(b)$, then there exists $x \in [a, b]$ with $f(x) = c$
(Figure~\ref{fig:IVT}). The theorem asserts that $x$ exists without, in
general, telling us how to find it; indeed, in constructive analysis only an
approximate version of it can be proved. Its proof rests on the
completeness of the real numbers, which brings us to the second appearance
of ideal elements.

How does one construct the real numbers $\R$ from the rational numbers $\Q$?
Roughly speaking, real numbers are limits of sequences of rational numbers.
This leads to the construction of $\R$ by \emph{Cauchy sequences} in $\Q$,
due independently to M\'eray (1869) and Cantor \cite{Cantor}. 

Another method, very similar to his construction of ideals, is again due to Dedekind \cite{DedekindCuts}. Take $x \in \R$ and
let
\[
  A = \{\, q \in \Q \mid q < x \,\}
\]
be the set of all rational numbers less than $x$. How can one characterize
such subsets $A \subseteq \Q$ without referring to $x$?

\begin{definition}\label{def:cut}
  A subset $A \subseteq \Q$ is a \emph{Dedekind cut} if
  \begin{enumerate}
    \item[(1)] $A \neq \emptyset$ and $A \neq \Q$;
    \item[(2)] if $a \in A$ and $b \in \Q$ with $b < a$, then $b \in A$;
    \item[(3)] $A$ has no largest element.
  \end{enumerate}
\end{definition}

Condition (3) is a normalization: without it, a rational number $r$ would
be represented by two cuts, $\{q < r\}$ and $\{q \leq r\}$. The idea is that
\[
  A = \text{all rational numbers less than an ``ideal'' element},
\]
and once again the ideal element is defined to be the set itself: $\R$ is
the set of Dedekind cuts. For example, $\sqrt{2}$ is the cut
$\{q \in \Q \mid q < 0 \text{ or } q^2 < 2\}$. Cuts are ordered by
inclusion, and completeness comes for free: the union of a nonempty family of
cuts that is bounded above is again a cut, and it is the least upper bound
of the family.

\section{One idea, two constructions}\label{sec:conclusion}

The two constructions are instances of one idea. In a commutative ring $R$
we have the \emph{divisibility relation}: $a \mid b$ if there exists
$r \in R$ with $ar = b$. In $\Q$ we have the \emph{ordering relation}
$a \leq b$. Each relation gives rise to a notion of ideal element:

\begin{center}
  \renewcommand{\arraystretch}{1.3}
  \begin{tabular}{lll}
    \toprule
    relation & notion & closure property \\
    \midrule
    divisibility $a \mid b$ & ideal $I \subseteq R$ &
      $a \in I$ and $a \mid b \implies b \in I$ \\
    ordering $a \leq b$ & Dedekind cut $A \subseteq \Q$ &
      $a \in A$ and $b \leq a \implies b \in A$ \\
    \bottomrule
  \end{tabular}
\end{center}

The closure property for ideals is exactly condition~(2) of
Definition~\ref{def:ideal}, and the closure property for cuts is
condition~(2) of Definition~\ref{def:cut}. In both cases a missing element
is replaced by the set of ordinary elements lying on one side of it: the
elements it divides, or the rationals below it.


Like the thirty birds on the summit of Mount Qaf, the ideal element we were
looking for turns out to be the collection itself.

\section{More ideal elements}\label{sec:more}

The pattern of the previous sections, in which a missing element is replaced
by the collection of ordinary objects that point to it, appears throughout
mathematics. We end with two further examples, one from geometry and one
that turns the idea around.

\subsection{Points at infinity}

Two distinct lines in the plane meet in exactly one point, unless they are
parallel. Since the seventeenth century, geometers have removed this
exception by adding \emph{ideal points}, or \emph{points at infinity}, at
which parallel lines are declared to meet. But what should such a point be?

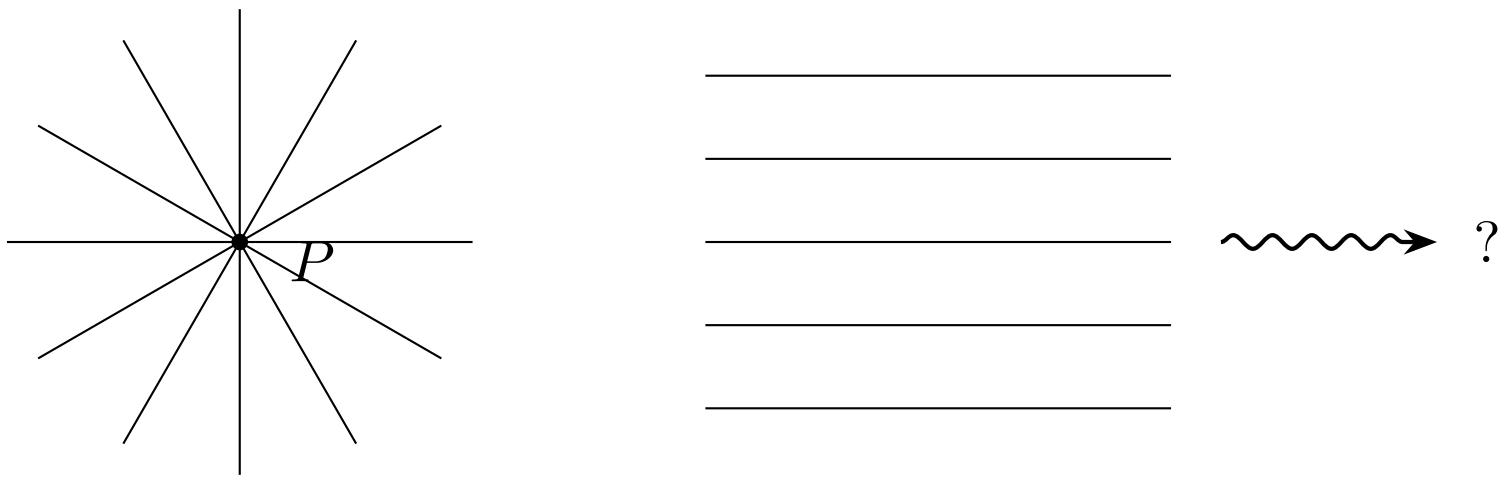
\begin{figure}[ht]
  \centering
  \begin{tikzpicture}[scale=1.1]
    \foreach \a in {0,30,...,150}
      \draw (\a:1.4) -- (\a+180:1.4);
    \fill (0,0) circle (0.05);
    \node at (-15:0.45) {$P$};
    \begin{scope}[shift={(4.2,0)}]
      \foreach \y in {-1,-0.5,0,0.5,1}
        \draw (-1.4,\y) -- (1.4,\y);
      \draw[wavy] (1.7,0) -- (3.0,0);
      \node at (3.3,0) {$?$};
    \end{scope}
  \end{tikzpicture}
  \caption{Left: the pencil of lines through an ordinary point $P$. Right: a
    family of parallel lines, a pencil whose center is missing; the family
    itself is taken to be the point at infinity.}
  \label{fig:pencils}
\end{figure}

Following the pattern, we first describe an ordinary point by the lines that
point to it. A point $P$ determines the \emph{pencil} of all lines through
$P$, and $P$ can be recovered from this pencil as the intersection of any two
of its lines. A family of mutually parallel lines looks exactly like a pencil
whose center is missing (Figure~\ref{fig:pencils}). So we let the family
itself be the missing point.

\begin{definition}\label{def:infinity}
  For a line $\ell$ in $\R^2$, the \emph{point at infinity} of $\ell$ is the
  set
  \[
    [\ell] = \{\, m \mid m \text{ is a line in } \R^2 \text{ parallel to }
    \ell \,\},
  \]
  where $\ell$ counts as parallel to itself. The \emph{projective plane} is
  $\R^2$ together with all points at infinity. Its lines are the sets
  $\ell \cup \{[\ell]\}$, for $\ell$ a line in $\R^2$, together with the
  \emph{line at infinity}, which consists of all points at infinity.
\end{definition}

Now any two distinct lines of the projective plane meet in exactly one
point. Two non-parallel lines $\ell$ and $m$ meet in a point of $\R^2$ and
have different points at infinity; two distinct parallel lines meet only at
their common point at infinity $[\ell] = [m]$; and $\ell \cup \{[\ell]\}$
meets the line at infinity exactly at $[\ell]$. As with ideals and cuts, we
never had to find the place where parallel lines meet: the collection of
parallel lines \emph{is} their meeting point.

\subsection{Points as ideals}

Finally, the idea can be run in reverse: ordinary points can themselves be
viewed as ideals (in the polynomial ring). A point $a \in \mathbb{C}$ determines the ideal
\[
  \mathfrak{m}_a = \{\, f \in \mathbb{C}[x] \mid f(a) = 0 \,\} = (x - a)
\]
of all polynomials vanishing at $a$, and $a$ can be recovered from
$\mathfrak{m}_a$. Moreover, every maximal ideal of $\mathbb{C}[x]$ is of
this form, so the points of $\mathbb{C}$ are exactly the maximal ideals of
$\mathbb{C}[x]$.

Grothendieck turned this into a definition: for any commutative ring $R$,
the prime ideals of $R$ are taken to be the points of a geometric space, the
\emph{spectrum} $\operatorname{Spec} R$. In this picture the prime numbers
become points of $\operatorname{Spec} \Z$, and the ideal primes of Kummer and
Dedekind in $\Z[\zeta_p]$ become points lying over them. The ideal elements,
first invented to fill gaps, have become the points themselves.

\section*{AI disclosure}
The mathematical and historical content of this paper is due to the authors; AI tools were used to assist in its writing.

\end{document}